\documentclass[11pt,a4paper,reqno]{amsart}
\usepackage[margin=27mm]{geometry}
\usepackage{amsmath,amssymb,amsthm,mathtools,booktabs,array}
\usepackage{placeins}
\usepackage[hidelinks]{hyperref}
\newtheorem{theorem}{Theorem}[section]
\newtheorem{proposition}[theorem]{Proposition}
\newtheorem{lemma}[theorem]{Lemma}
\newtheorem{corollary}[theorem]{Corollary}
\theoremstyle{definition}
\newtheorem{definition}[theorem]{Definition}
\theoremstyle{remark}
\newtheorem{remark}[theorem]{Remark}
\newcommand{\R}{\mathbb R}

\newcommand{\g}{\mathfrak g}
\newcommand{\ad}{\operatorname{ad}}
\newcommand{\Id}{\operatorname{Id}}
\newcommand{\rank}{\operatorname{rank}}
\newcommand{\Sp}{\operatorname{Sp}}
\newcommand{\Ann}{\operatorname{Ann}}
\newcommand{\Lag}{\operatorname{Lag}}
\newcommand{\IGr}{\operatorname{IGr}}
\newcommand{\SkewMat}{\operatorname{Skew}}
\newcommand{\calK}{\mathcal K}
\newcommand{\calM}{\mathcal M}
\title{Irreducible Symplectic Lie Algebras: Classification and Lagrangian Geometry}
\usepackage{etoolbox}
\makeatletter
\patchcmd{\@setauthors}{\MakeUppercase{\authors}}{\authors}{}{}
\makeatother

\author{T. A\"it Aissa}
\address{Universit\'e Ibn Tofail, Facult\'e des Sciences, Laboratoire L.A.G.A., K\'enitra, Maroc}
\email{tarik.aitaissa@uit.ac.ma}
\author{S. El Bourkadi}
\address{Universit\'e Ibn Tofail, Facult\'e des Sciences, Laboratoire L.A.G.A., K\'enitra, Maroc}
\email{said.elbourkadi@uit.ac.ma}
\author{M. W. Mansouri}
\address{Universit\'e Ibn Tofail, Facult\'e des Sciences, Laboratoire L.A.G.A., K\'enitra, Maroc}
\email{mansourimohammed.wadia@uit.ac.ma}

\date{}
\begin{document}
	\begin{abstract}
		We classify real irreducible symplectic Lie algebras by alternating matrices modulo permutations. A finite matching criterion detects Lagrangian subalgebras and determines the codimension of their locus. We classify the compatible positive K\"ahler structures by pairs of Gram matrices and compute their moduli dimension. All compatible metrics share an intrinsic flat Levi-Civita connection, for which every Lagrangian subalgebra is totally geodesic.
	\end{abstract}
	\maketitle
	\markboth{T. A\"it Aissa, S. El Bourkadi, and M. W. Mansouri}{Irreducible symplectic Lie algebras: classification and Lagrangian geometry}
	
	\section{Introduction}
	A symplectic Lie algebra is a pair $(\g,\omega)$ consisting of a finite-dimensional real Lie algebra and a nondegenerate alternating two-cocycle. Double extensions, developed by Medina and Revoy \cite{MR} and Dardi\'e and Medina \cite{DM,DMK}, and the low-dimensional classifications \cite{Ov,CS} provide complementary approaches to these structures. Baues and Cort\`es \cite{BC,BCpreprint} introduced a reduction theory along isotropic ideals, assigning to each symplectic pair a unique irreducible base up to symplectic isomorphism; see also the algebraic treatment in \cite{ABD}. An irreducible pair admits no nonzero isotropic ideal, but may admit a Lagrangian subalgebra. Baues and Cort\`es established splitting results, exhibited eight-dimensional examples without such subalgebras, and related their existence to symplectic reduction \cite[Propositions~3.12, 3.19 and 3.21 and Corollary~3.20]{BCpreprint}. All numbered references to Baues and Cort\`es in this paper follow the arXiv version~2 \cite{BCpreprint}; the published monograph \cite{BC} is cited separately for the general theory.
	
	We address the classification and the Lagrangian existence problem in arbitrary dimension. The intrinsic decomposition $\g=H\ltimes V$, with $\dim H=2k$ and $\dim V=2m$, reduces the problem to signed rotation characters on $H$. The signs record the symplectic orientations of the rotation planes, including when a character is repeated. The classifications in dimensions six and eight in \cite[Section~2]{AEMS} provide a complementary low-dimensional approach.
	
	The existence of a flat K\"ahler structure on an irreducible symplectic Lie group is already noted by Baues and Cort\`es \cite[Introduction, p.~6, and Section~3.4]{BCpreprint}, building on the structure theory of Dardi\'e and Medina \cite{DMK}. Our K\"ahler results concern instead the full family of positive compatible complex structures on a fixed symplectic pair, the simultaneous matrix invariants and dimension of their moduli, the independence of the Levi-Civita connection from the compatible complex structure, and the total geodesicity of all Lagrangian subalgebras. These results relate the K\"ahler geometry directly to the matching criterion.
	
	\smallskip
	\noindent\textbf{Main results.}
	\begin{enumerate}
		\item Theorem~\ref{classification} classifies irreducible pairs by admissible skew-symmetric matrices $K$ of rank $2k$ modulo simultaneous permutations of their indices. Proposition~\ref{reconstruction} reconstructs both the bracket and the symplectic form from $K$.
		\item Theorems~\ref{adapted} and \ref{matching} reduce the existence of a Lagrangian subalgebra to a finite linear test: $C_{\mathcal P}^{t}KC_{\mathcal P}=0$ for at least one maximum matching $\mathcal P$ of the character indices.
		\item Theorem~\ref{dimension} determines the exact codimension of the Lagrangian locus:
		\[
		c_{k,m}=k\left(\left\lceil\frac m2\right\rceil-k\right)+\frac{k(k-1)}2.
		\]
		Except in dimension six, its complement is open dense in each irreducible stratum.
		\item Theorem~\ref{underlying} classifies the underlying Lie algebras by signed permutation orbits of kernels. Their moduli dimension is $2k(m-2k)$; the additional symplectic parameters have dimension $k(2k-1)$.
		\item Theorems~\ref{kahlercompat} and \ref{kahlerclassification} classify the compatible flat K\"ahler structures by pairs of Gram matrices. Their moduli dimension is $k(2m-k)$. All compatible metrics share an intrinsic flat symplectic connection, and every Lagrangian subalgebra is totally geodesic for this connection (Theorem~\ref{laggeodesic}).
	\end{enumerate}
	Section~\ref{sec:low} illustrates the results in dimensions six to twelve. Theorem~\ref{general} extends the existence test to arbitrary symplectic Lie algebras via their irreducible bases.
	In dimension eight the general matching test takes the particularly simple form $(p-q)(p+1)(q+1)=0$ in the normalized character coordinates of Section~\ref{sec:running}; see \eqref{dim8}.
	Unless explicitly stated otherwise, equivalence means symplectic Lie algebra isomorphism. Section~\ref{sec:underlying} treats the underlying Lie algebras separately. The eight-dimensional case serves as a running example.
	
	\section{Classification by signed rotation characters}
	\subsection{The intrinsic splitting}
	We use the convention
	\[
	d\omega(x,y,z)=-\omega([x,y],z)+\omega([x,z],y)-\omega([y,z],x).
	\]
	An ideal $\mathfrak i$ is isotropic if $\omega|_{\mathfrak i\times\mathfrak i}=0$. A pair is irreducible if it has no nonzero isotropic ideal. We exclude the zero algebra from the moduli spaces considered below.
	
	We recall the structural theorem in the form of Proposition~3.15 of \cite{BCpreprint}; see also \cite{BC} and \cite{ABD}.
	\begin{theorem}\label{structure}
		Let $(\g,\omega)$ be a nonzero irreducible real symplectic Lie algebra. Then $V=[\g,\g]$ is abelian and symplectic, $H=V^{\perp_\omega}$ is an abelian symplectic subalgebra, and
		\[
		\g=H\ltimes V.
		\]
		The action of $H$ on $V$ is faithful, and $V$ decomposes into a symplectically orthogonal sum of two-dimensional irreducible real $H$-modules.
	\end{theorem}
	
	Write $\eta=\omega|_H$, $\sigma=\omega|_V$, $\dim H=2k$, and $\dim V=2m$. Nontriviality and faithfulness give $k\geq1$. On each irreducible plane $V_i$, the action is by commuting infinitesimal symplectic endomorphisms. A nonzero action on that plane has nonreal conjugate eigenvalues, which are purely imaginary since its trace is zero. After choosing a symplectic basis $(x_i,y_i)$, there exists a nonzero real covector $\chi_i$ on $H$ such that
	\begin{equation}\label{model}
		\begin{aligned}
			[h,x_i]&=\chi_i(h)y_i,& [h,y_i]&=-\chi_i(h)x_i,\\
			\omega&=\eta+\sum_{i=1}^m x^i\wedge y^i.
		\end{aligned}
	\end{equation}
	All other brackets between the summands vanish. We put $\sigma_i=x^i\wedge y^i$ and let $J_i x_i=y_i$, $J_i y_i=-x_i$. The sign of $\chi_i$ is specified by $\sigma_i(v,J_iv)>0$ for $v\ne0$.
	
	\begin{definition}
		A signed rotation character is a covector $\chi_i$ appearing in \eqref{model} relative to a positive compatible complex structure $J_i$ on its symplectic plane. A character list is admissible if its entries are nonzero, span $H^*$, and no two entries are opposite.
	\end{definition}
	
	The use of signed characters is important when the same real rotation module occurs several times. In the convention above, equal characters are allowed, whereas opposite characters are not.
	\begin{theorem}\label{admissible}
		The symplectic Lie algebra defined by \eqref{model} is irreducible if and only if its character list is admissible. Conversely, every nonzero irreducible real symplectic Lie algebra is obtained from an admissible list. Thus $m\geq 2k$.
	\end{theorem}
	\begin{proof}
		The displayed brackets define a Lie algebra since the action of $H$ is abelian; the form is closed since each $\rho(h)=\ad_h|_V$ is infinitesimally symplectic. Nondegeneracy follows from the orthogonal sum. A zero character yields a central isotropic line. If the characters do not span $H^*$, a common kernel vector in $H$ gives another central line.
		
		Suppose $\chi_i=-\chi_j$. The map $T:V_i\to V_j$ defined by $T x_i=x_j$ and $T y_i=-y_j$ is anti-symplectic and satisfies $TJ_i=-J_jT$. Its graph is an isotropic $H$-invariant plane and hence an ideal of $\g$.
		
		Conversely, suppose the list is admissible. Every nonzero ideal $I$ meets $V$ nontrivially: if $I\cap V=0$, then $[I,V]=0$, and faithfulness forces the projection of $I$ to $H$ to vanish, a contradiction. Let $B=I\cap V$. Choose $h_0\in H$ outside the finitely many hyperplanes on which a nonzero character vanishes or two characters with distinct absolute character classes have equal absolute values. The spectral projections of $\rho(h_0)^2$ preserve $B$ and separate the common absolute character blocks. On each block the signed characters are all equal, by admissibility. The action of $h_0$ is a nonzero scalar multiple of a positive compatible complex structure. A nonzero invariant subspace of such a block cannot be isotropic, since it contains $v$ and $Jv$ for some nonzero $v$. Thus $B$, and therefore $I$, is not isotropic. The converse construction follows from Theorem~\ref{structure} and the plane normal forms described above.
	\end{proof}
	
	\begin{remark}
		The condition of distinctness for rotation modules must be interpreted with attention to the symplectic signs and their multiplicities. For instance, if $\chi_1=\chi_3$ and $\chi_1,\chi_2$ are independent, the form in \eqref{model} is irreducible: the repeated block has a positive compatible complex structure. Reversing the sign of the symplectic form on one of the two repeated planes instead makes their signed characters opposite, producing an isotropic graph ideal. This is why the explicit signed criterion is used here rather than an assumption of multiplicity-free weights; compare \cite[Theorem~3.16]{BCpreprint}.
	\end{remark}
	
	\subsection{Equivalence of character lists}
	The decomposition $H=V^{\perp_\omega}$ and $V=[\g,\g]$ is intrinsic. Therefore no change of complementary subalgebra is needed when classifying symplectic pairs.
	\begin{theorem}\label{equiv}
		Two admissible data $(H,\eta;\chi_1,\ldots,\chi_m)$ and $(H',\eta';\chi'_1,\ldots,\chi'_{m'})$ determine symplectically isomorphic Lie algebras if and only if $m=m'$ and there exist a symplectic isomorphism $A:H\to H'$ and a permutation $\pi\in S_m$ such that
		\[
		\chi'_{\pi(i)}\circ A=\chi_i,\qquad 1\leq i\leq m.
		\]
	\end{theorem}
	\begin{proof}
		A symplectic Lie algebra isomorphism preserves the intrinsic decomposition, hence restricts to a symplectic map $A$ and a symplectic intertwiner between the rotation representations. Simultaneous complex diagonalization matches the real isotypic blocks indexed by covectors modulo sign. Fix a signed character $\chi$ in the source. The compatible complex structure on its block is positive. On a target block with pulled-back character $-\chi$, the intertwining relation would reverse the positive complex structure; this contradicts symplecticity by evaluating $\sigma(v,Jv)$ on a nonzero vector. Thus the signed lists agree, including their multiplicities. Conversely, a signed matching yields a symplectic isomorphism of the individual planes intertwining the actions, and its direct sum with $A$ is the required isomorphism.
	\end{proof}
	
	\subsection{A complete matrix invariant}
	Let $\eta^\vee$ be the symplectic form on $H^*$ defined by
	\[
	\eta^\vee(\alpha,\beta)=\eta(\sharp\alpha,\sharp\beta),
	\qquad \eta(\sharp\alpha,\cdot)=\alpha.
	\]
	Define the matrix $K$ by $K_{ij}=\eta^\vee(\chi_i,\chi_j)$. If $T:\R^m\to H^*$ sends the standard vectors $\varepsilon_i$ to $\chi_i$, then $K$ is the matrix of $T^*\eta^\vee$. Since $T$ is onto, $\ker T=\ker K$.
	
	For $k\geq1$ and $m\geq2k$ put
	\begin{equation}\label{Kspace}
		\calK_{k,m}=\left\{K\in\SkewMat_m(\R):
		\begin{array}{l}
			\rank K=2k,\\
			K_{i\bullet}\ne0\text{ for every }i,\\
			K_{i\bullet}+K_{j\bullet}\ne0\text{ for }i\ne j
		\end{array}\right\}.
	\end{equation}
	Here $K_{i\bullet}$ is the $i$th row. The conditions express the admissibility of the character list, and do not exclude equal rows. Fix a symplectic space $(E,\tau)$ of dimension $2k$ and let $\mathcal X_{k,m}$ be the open set of surjective maps $T:\R^m\to E$ whose columns are nonzero and no two are opposite. It is the space of labeled admissible character lists. Write $\Phi(T)=T^*\tau$ for the corresponding matrix in the standard basis.
	\begin{theorem}\label{classification}
		The moduli space of nonzero real irreducible symplectic Lie algebras of dimension $2(k+m)$ whose derived ideal has dimension $2m$ is in bijection with
		\begin{equation}\label{moduli}
			\calM_{k,m}=\calK_{k,m}/S_m,
			\qquad K\sim P^tKP,
		\end{equation}
		where $P$ ranges over permutation matrices. Distinct admissible pairs $(k,m)$ give disjoint moduli strata. Moreover, $\Phi:\mathcal X_{k,m}\to\calK_{k,m}$ is a smooth principal $\Sp(E)$-bundle, for the free action by postcomposition (equivalently, the right action $T\cdot A=A^{-1}T$).
	\end{theorem}
	\begin{proof}
		Two labeled spanning lists with the same matrix $K$ induce maps $T,T'$ with the same kernel. The assignment $T u\mapsto T'u$ therefore defines a symplectic linear isomorphism of the dual symplectic spaces. Its dual inverse gives a symplectic isomorphism of $H$ and $H'$ satisfying the character matching of Theorem~\ref{equiv}. Conversely, such a matching preserves $K$ after the corresponding permutation.
		
		To realize any matrix $K\in\calK_{k,m}$, let $E=\R^m/\ker K$ and endow it with the symplectic form induced by $(u,v)\mapsto u^tKv$. Let $\chi_i$ be the image of $\varepsilon_i$ in $E$. Identify $E$ with the symplectic dual of a $2k$-dimensional space $(H,\eta)$. The images of the standard vectors span $E$, and the row conditions ensure that they are nonzero and that no two are opposite. Theorem~\ref{admissible} now constructs the desired irreducible pair. Finally, $V$ and $H$ are intrinsic, so the dimensions $2m$ and $2k$ cannot change under isomorphism.
		
		For the bundle assertion, the fibers of $\Phi$ are precisely the free $\Sp(E)$-orbits by the labeled-list argument above. Fix $K\in\calK_{k,m}$ and an invertible principal submatrix $K_I$ of order $2k$. The same index set works on an open neighborhood $\mathcal O$ of $K$. In a fixed basis of $E$ with form matrix $J_E$, choose an invertible matrix $B(K'_I)$ smoothly for $K'\in\mathcal O$ so that
		\[
		B(K'_I)^tJ_E B(K'_I)=K'_I.
		\]
		Such a choice exists locally: the congruence map $B\mapsto B^tJ_E B$ on invertible matrices is a submersion. At the identity its differential is $X\mapsto X^tJ_E+J_EX$; for any alternating matrix $F$, the choice $X=\tfrac12J_E^{-1}F$ gives $F$. Translation yields surjectivity at every invertible $B$. Shrinking $\mathcal O$ if necessary, the columns $B(K'_I)(K'_I)^{-1}K'_{I,j}$ define a smooth local section $T_{K'}$ of $\Phi$: their pairings are $K'_{ij}$, by the rank condition. The row restrictions ensure admissibility.
		
		For $T\in\Phi^{-1}(\mathcal O)$, put $K'=\Phi(T)$. There is a unique $A\in\Sp(E)$ such that $T=A\circ T_{K'}$. This $A$ depends smoothly on $T$, since its matrix is $T_I B(K'_I)^{-1}$, where $T_I$ consists of the columns indexed by $I$. Thus $(K',A)\mapsto A\circ T_{K'}$ is a smooth local trivialization. These trivializations prove the principal-bundle assertion.
	\end{proof}
	
	The following proposition makes the matrix invariant effective in a basis.
	\begin{proposition}\label{reconstruction}
		Let $K\in\calK_{k,m}$ and choose an ordered set $I=(i_1,\ldots,i_{2k})$ for which the principal submatrix $K_I=(K_{i_a i_b})$ is invertible. Put
		\[
		c_j=K_I^{-1}K_{I,j},\qquad K_{I,j}=(K_{i_a j})_a.
		\]
		In the basis $h_1,\ldots,h_{2k},x_1,y_1,\ldots,x_m,y_m$, a representative of $K$ is given by
		\begin{equation}\label{reconstruct}
			\begin{aligned}
				[h_a,x_j]&=(c_j)_a y_j,& [h_a,y_j]&=-(c_j)_a x_j,\\
				\omega&=\sum_{a<b}(-K_I^{-1})_{ab}h^a\wedge h^b+\sum_{j=1}^m x^j\wedge y^j.
			\end{aligned}
		\end{equation}
		All unlisted brackets are zero, up to skew-symmetry.
	\end{proposition}
	\begin{proof}
		Such an index set exists by choosing $2k$ independent characters in the quotient construction of Theorem~\ref{classification}. The columns $c_j$ are their coordinates in the resulting basis of $H^*$. The matrix of the dual symplectic form of $-K_I^{-1}$ is $K_I$. Since $K$ has rank $2k$, one has $c_i^tK_Ic_j=K_{ij}$. Formula \eqref{reconstruct} therefore recovers the given invariant and defines an irreducible pair.
	\end{proof}
	
	\subsection{A running example in dimension eight}
	\label{sec:running}
	Take $(k,m)=(1,3)$. After a permutation, choose the first two indices so that $K_{12}=a>0$ is the largest absolute entry of $K$. Write $\chi_3=p\chi_1+q\chi_2$. The resulting matrices are
	\begin{equation}\label{runningK}
		K=a\begin{pmatrix}0&1&q\\-1&0&-p\\-q&p&0\end{pmatrix},
		\quad |p|,|q|\leq1,
		\quad (p,q)\notin\{(0,0),(-1,0),(0,-1)\}.
	\end{equation}
	Proposition~\ref{reconstruction}, with $I=(1,2)$, gives the coordinate columns $(1,0)^t,(0,1)^t,(p,q)^t$. Thus the nonzero brackets, up to skew-symmetry, are
	\[
	\begin{aligned}
		[h_1,x_1]&=y_1,&[h_1,y_1]&=-x_1,\\
		[h_2,x_2]&=y_2,&[h_2,y_2]&=-x_2,\\
		[h_1,x_3]&=py_3,&[h_1,y_3]&=-px_3,\\
		[h_2,x_3]&=qy_3,&[h_2,y_3]&=-qx_3,
	\end{aligned}
	\]
	and the symplectic form is
	\[
	\omega=a^{-1}h^1\wedge h^2+\sum_{j=1}^3 x^j\wedge y^j.
	\]
	The row conditions in \eqref{Kspace} exclude exactly the three points in \eqref{runningK}; repetitions such as $(1,0)$ and $(0,1)$ are allowed. The scale $a$ and the permutation orbit of $K$ are intrinsic. We return to this example in Section~\ref{sec:matching} to distinguish the pairs with and without Lagrangian subalgebras.
	
	\section{Lagrangian subalgebras}
	\subsection{Invariant Lagrangian subspaces of the rotation representation}
	A Lagrangian subalgebra of a $2n$-dimensional symplectic Lie algebra is an isotropic Lie subalgebra of dimension $n$. No nonzero irreducible pair has a Lagrangian ideal. For the existence of Lagrangian subalgebras, we first analyze invariant subspaces of the abelian ideal.
	
	Let $W\subset H$ be any linear subspace, and write $\alpha_i=\chi_i|_W$. For $\alpha\in W^*$ let $n_\alpha=\#\{i:\alpha_i=\alpha\}$. Combine the planes of zero restricted character into $V_0$ and, for each nonzero unordered class $\{\alpha,-\alpha\}$, combine its planes into $V_{\{\pm\alpha\}}$. These are mutually symplectically orthogonal invariant summands.
	\begin{lemma}\label{balance}
		The space $V$ admits a $W$-invariant Lagrangian subspace if and only if
		\begin{equation}\label{balanced}
			n_\alpha=n_{-\alpha}\qquad\text{for every nonzero }\alpha\in W^*.
		\end{equation}
		There is no condition on the multiplicity $n_0$.
	\end{lemma}
	\begin{proof}
		Choose $w_0\in W$ such that nonzero restricted characters do not vanish at $w_0$ and distinct absolute character classes give distinct squared frequencies. If $W=0$, the assertion is immediate. Otherwise the choice is possible by avoidance of finitely many proper hyperplanes. The spectral projections of $\rho(w_0)^2$ split any invariant subspace along the summands above. An invariant Lagrangian subspace is Lagrangian in each summand after intersection, by dimension and isotropy.
		
		Fix a nonzero class and denote its positive and negative parts by $V_+$ and $V_-$. The operator $J$ acting by $J_i$ on $V_+$ and $-J_i$ on $V_-$ makes this block into a complex vector space. The symmetric form $g(u,v)=\sigma(u,Jv)$ has real signature $(2n_\alpha,2n_{-\alpha})$. A $W$-invariant isotropic subspace of the block is $J$-invariant and totally isotropic for $g$. Thus its real dimension is at most $2\min(n_\alpha,n_{-\alpha})$. The required Lagrangian dimension is $n_\alpha+n_{-\alpha}$, which is attainable only when the multiplicities agree.
		
		If the multiplicities agree, pair the corresponding planes. For a pair with opposite restricted characters, the graph of the map $x_i\mapsto x_j$, $y_i\mapsto-y_j$ is invariant and Lagrangian in $V_i\oplus V_j$. Take the direct sum of these graphs and any Lagrangian subspace of the fixed summand $V_0$. This yields the desired invariant Lagrangian subspace.
	\end{proof}
	
	\subsection{Adapted Lagrangian subalgebras}
	Call a Lagrangian subalgebra adapted if it is a direct sum $U\oplus B$, with $U$ Lagrangian in $H$, $B$ Lagrangian in $V$, and $[U,B]\subset B$. In this case the sum is a semidirect product of abelian Lie algebras. In general a Lagrangian subalgebra need not be adapted. The next result shows that this causes no difficulty for existence.
	\begin{theorem}\label{adapted}
		Let $(\g,\omega)$ be an irreducible pair represented by \eqref{model}. The following assertions are equivalent:
		\begin{enumerate}
			\item $\g$ admits a Lagrangian subalgebra.
			\item $\g$ admits an adapted Lagrangian subalgebra $U\ltimes B$.
			\item There exists $U\in\Lag(H,\eta)$ for which the multiset of restricted characters $\{\chi_i|_U\}_{i=1}^m$ is invariant under negation.
		\end{enumerate}
	\end{theorem}
	\begin{proof}
		We prove $(1)\Rightarrow(2)$ in four steps: the coisotropy of the projection, the surjectivity of the induced map, triviality of the quotient action, and the construction of an adapted subalgebra.
		
		\smallskip\noindent\emph{Step 1. The projection is coisotropic.}
		Suppose $\mathfrak l$ is a Lagrangian subalgebra. Put $B_0=\mathfrak l\cap V$ and $W=\operatorname{pr}_H\mathfrak l$. Since $\mathfrak l=\mathfrak l^{\perp_\omega}$ and $H\perp V$, one has
		\begin{equation}\label{cois}
			W^{\perp_\eta}=H\cap\mathfrak l\subset W.
		\end{equation}
		Thus $W$ is coisotropic. The subspace $B_0$ is isotropic and $W$-invariant, because $V$ is abelian and $\mathfrak l$ is a subalgebra.
		
		\smallskip\noindent\emph{Step 2. The induced map is surjective.}
		Set $Q=B_0^{\perp_\sigma}/B_0$, with induced symplectic form $\sigma_Q$ and induced action $\rho_Q$ of $W$. For every $h\in W$, write a lift in $\mathfrak l$ as $h+v_h$. Its orthogonality to $B_0$ implies $v_h\in B_0^{\perp_\sigma}$, and its class $f(h)=[v_h]\in Q$ is independent of the lift. This defines a linear map $f:W\to Q$. Isotropy and closure of $\mathfrak l$ give respectively
		\begin{equation}\label{fconditions}
			f^*\sigma_Q=-\eta|_W,\qquad
			\rho_Q(h)f(h')=\rho_Q(h')f(h).
		\end{equation}
		The second equality follows because the bracket of the two lifts belongs to $\mathfrak l\cap V=B_0$.
		
		Let $r=\dim W$. Since $\dim B_0=k+m-r$, it follows that
		\[
		\dim Q=2(r-k)=\rank(\eta|_W),
		\]
		where the second equality follows from \eqref{cois}. The first identity in \eqref{fconditions} implies that $f$ has rank at least $\dim Q$, so $f$ is onto.
		
		\smallskip\noindent\emph{Step 3. The quotient action is trivial.}
		The commuting action on $Q$ is semisimple with purely imaginary eigenvalues: it is a subquotient of a simultaneously diagonalizable complexified representation. Write $Q=Q_0\oplus Q_1$, where $Q_0$ is the fixed subspace and $Q_1$ is the sum of the nonzero weight spaces, taken over the reals. The two summands are symplectically orthogonal, since invariant symplectic pairings vanish between weights whose sum is nonzero; both summands are nondegenerate. If $Q_1\ne0$, choose $h_0\in W$ with $\rho_Q(h_0)$ invertible on $Q_1$. The projection $f_1$ of $f$ to $Q_1$ satisfies
		\[
		f_1(h)=\rho_Q(h)v_0,
		\qquad v_0=(\rho_Q(h_0)|_{Q_1})^{-1}f_1(h_0).
		\]
		For $h,h'\in W$, the operators $A=\rho_Q(h)$ and $A'=\rho_Q(h')$ commute and are infinitesimally symplectic. Hence
		\[
		\sigma_Q(Av_0,A'v_0)=-\sigma_Q(v_0,AA'v_0)=0.
		\]
		Indeed, $AA'$ is self-adjoint relative to $\sigma_Q$, since $A$ and $A'$ are commuting infinitesimally symplectic operators. Consequently,
		\[
		\sigma_Q(v_0,AA'v_0)=\sigma_Q(AA'v_0,v_0)=-\sigma_Q(v_0,AA'v_0),
		\]
		so this scalar vanishes. The image of $f_1$ is therefore isotropic. But $f_1$ is onto $Q_1$ and $Q_1$ is nondegenerate, a contradiction unless $Q_1=0$. Thus the action of $W$ on $Q$ is trivial.
		
		\smallskip\noindent\emph{Step 4. Construction of an adapted subalgebra.}
		Choose any Lagrangian subspace of $Q$ and take its inverse image $B$ in $B_0^{\perp_\sigma}$. This is a $W$-invariant Lagrangian subspace of $V$ containing $B_0$. Since $W$ is coisotropic in $H$, choose a Lagrangian subspace $U$ of $H$ contained in $W$. Then $U\ltimes B$ is adapted. This proves that (1) implies (2). The converse is immediate, and equivalence of (2) and (3) is Lemma~\ref{balance}.
	\end{proof}
	
	\subsection{Description of Lagrangian subalgebras}
	The proof also yields a parametrization of arbitrary Lagrangian subalgebras.
	\begin{proposition}\label{alllag}
		The Lagrangian subalgebras are in bijection with triples $(W,B_0,f)$ such that:
		\begin{enumerate}
			\item $W\subset H$ is coisotropic;
			\item $B_0\subset V$ is isotropic and $W$-invariant, with $\dim B_0=k+m-\dim W$;
			\item $W$ acts trivially on $Q=B_0^{\perp_\sigma}/B_0$, and $f:W\to Q$ induces an anti-symplectic isomorphism $W/W^{\perp_\eta}\to Q$.
		\end{enumerate}
		The subalgebra associated to these data is
		\begin{equation}\label{laggraph}
			\mathfrak l=\{h+v:h\in W,\ v\in B_0^{\perp_\sigma},\ [v]=f(h)\}.
		\end{equation}
		It is adapted precisely when $\dim W=k$.
	\end{proposition}
	\begin{proof}
		For a Lagrangian subalgebra the preceding proof gives the first two conditions and the triviality of the action on $Q$. Since $f$ is onto, its pullback relation in \eqref{fconditions} identifies its kernel with $W^{\perp_\eta}$ and yields the anti-symplectic isomorphism. Conversely, the space \eqref{laggraph} has dimension $\dim W+\dim B_0=k+m$ and is isotropic by the anti-symplectic identity. Its brackets are in $B_0$ since $W$ acts trivially on the quotient $Q$ and $B_0^{\perp_\sigma}$ is $W$-invariant. It is a Lie subalgebra. Both constructions recover the original data. If $\dim W=k$, the quotient $Q$ vanishes, so \eqref{laggraph} is $W\oplus B_0$ with both summands Lagrangian. The converse follows from the definition.
	\end{proof}
	
	For a fixed Lagrangian $U\subset H$ with balanced restricted characters, the adapted subalgebras are particularly easy to describe. On the fixed block $V_0$ the choice is any element of $\Lag(V_0)$. On a nonzero class with $n_\alpha=n_{-\alpha}=r_\alpha$, the invariant Lagrangian subspace is the graph of an anti-symplectic intertwiner $T:V_+\to V_-$, since its intersections with the definite positive and negative blocks vanish. It satisfies $TJ_+=-J_-T$, where $J_\pm$ denote the positive compatible structures on the two blocks. In unitary bases the space of such intertwiners is identified with $\mathrm U(r_\alpha)$ by composing with a fixed antiunitary isomorphism. Consequently, for fixed $U$, the space of choices is a product of a real Lagrangian Grassmannian with these unitary groups. Its dimension is
	\[
	\frac{n_0(n_0+1)}2+\sum_{\{\pm\alpha\},\ \alpha\ne0}r_\alpha^2.
	\]

	\begin{corollary}\label{minimal}
		If $m=2k$ or $m=2k+1$, every Lagrangian subalgebra is adapted.
	\end{corollary}
	\begin{proof}
		For the projection $W$ of any Lagrangian subalgebra, the proof of Theorem~\ref{adapted} provides a $W$-invariant Lagrangian subspace of $V$. Thus the nonzero restricted characters occur in opposite pairs. They span $W^*$ because the original characters span $H^*$. At most $\lfloor m/2\rfloor$ covectors, one from each pair, are needed to span $W^*$. Hence $k\leq\dim W\leq\lfloor m/2\rfloor$. Under either hypothesis the upper bound equals $k$, and Proposition~\ref{alllag} applies. The case $m=2k$ agrees with the splitting theorem in \cite[Corollary~3.20]{BCpreprint}.
	\end{proof}
	
	\section{A finite matrix criterion and the Lagrangian locus}\label{sec:matching}
	\subsection{Matchings and linear equations}
	A matching partition $\mathcal P$ of $\{1,\ldots,m\}$ has blocks of size one or two. To each block $A$ associate
	\[
	c_A=\sum_{i\in A}\varepsilon_i,\qquad
	\lambda_A=\sum_{i\in A}\chi_i.
	\]
	Let $C_{\mathcal P}$ be the matrix with columns $c_A$, in any fixed order, and let $E_{\mathcal P}$ be the span of the covectors $\lambda_A$ in $H^*$. A matching partition is called a maximum matching if it has $\lfloor m/2\rfloor$ pairs, with a single singleton when $m$ is odd.
	\begin{theorem}\label{matching}
		For an irreducible pair with matrix $K\in\calK_{k,m}$, the following are equivalent:
		\begin{enumerate}
			\item The pair admits a Lagrangian subalgebra.
			\item There is a matching partition $\mathcal P$ such that $E_{\mathcal P}$ is isotropic in $(H^*,\eta^\vee)$.
			\item There is a maximum matching partition $\mathcal P$ such that
			\begin{equation}\label{finite}
				C_{\mathcal P}^{t}K C_{\mathcal P}=0.
			\end{equation}
		\end{enumerate}
	\end{theorem}
	\begin{proof}
		For a balanced list of restricted characters on a Lagrangian $U$, pair each nonzero restriction with an opposite one, and put the zero restrictions into singleton blocks. The covectors $\lambda_A$ belong to $\Ann(U)$, a Lagrangian subspace of the dual symplectic space. Conversely, if $E_{\mathcal P}$ is isotropic, extend it to a Lagrangian subspace of $H^*$ and let $U$ be its annihilator in $H$. All paired restrictions then sum to zero and each singleton restriction is zero. Theorem~\ref{adapted} yields a Lagrangian subalgebra.
		
		If two singleton blocks remain, merge them into one pair. Their sum lies in the original isotropic span, so the isotropy condition persists. Iteration gives a maximum matching. Finally the entries of $C_{\mathcal P}^{t}K C_{\mathcal P}$ are the pairings $\eta^\vee(\lambda_A,\lambda_B)$, proving the equivalence.
	\end{proof}
	
	The criterion is independent of the representative in \eqref{moduli}: permuting the indices permutes the finite set of matching partitions. Writing $b=\lfloor m/2\rfloor$, there are $(2b)!/(2^b b!)$ maximum matchings when $m=2b$; when $m=2b+1$ there are $(2b+1)!/(2^b b!)$. Thus the test is finite for every dimension. The equations for distinct blocks are simply
	\begin{equation}\label{blocktest}
		\sum_{i\in A,\ j\in B}K_{ij}=0.
	\end{equation}
	One successful matching constructs an actual subalgebra: take a Lagrangian $U$ annihilating $E_{\mathcal P}$, and in $V$ take the sum of the planes spanned by $x_i+x_j,y_i-y_j$ for paired indices and the lines $\R x_i$ for singletons. This is a $U$-invariant Lagrangian subspace, including when both paired restrictions vanish.
	
	\subsection{The running example revisited}
	For the matrix \eqref{runningK}, the three maximum matchings are $12|3$, $13|2$ and $23|1$. The corresponding entries of $C_{\mathcal P}^t K C_{\mathcal P}$, up to sign, are $a(q-p)$, $a(1+p)$ and $a(1+q)$. Since $a>0$, the criterion becomes
	\begin{equation}\label{dim8}
		\text{a Lagrangian subalgebra exists}\quad\Longleftrightarrow\quad
		(p-q)(p+1)(q+1)=0.
	\end{equation}
	For $p=q$ one may take the span of $h_1-h_2,x_1+x_2,y_1-y_2,x_3$. For $p=-1$ use $h_1,x_1+x_3,y_1-y_3,x_2$, and for $q=-1$ use $h_2,x_2+x_3,y_2-y_3,x_1$. For example, $(p,q)=(1/2,1/2)$ satisfies the criterion whereas $(p,q)=(1/2,1/3)$ does not. This is an explicit necessary and sufficient version of the character obstruction studied in \cite[Proposition~3.21]{BCpreprint}.

	\subsection{Dimension of the ambient moduli space}
	The space $\mathcal X_{k,m}$ introduced in Section~2.3 is nonempty for $m\geq2k$ and has dimension $2km$. By Theorem~\ref{classification}, its matrix map $\Phi$ is a principal $\Sp(E)$-bundle. We now compute the dimension of the base explicitly.
	\begin{proposition}\label{ambdim}
		The space $\calK_{k,m}$ is a nonempty smooth semialgebraic manifold of dimension
		\begin{equation}\label{dimambient}
			d_{k,m}=2km-k(2k+1)=k(2m-2k-1).
		\end{equation}
		The finite quotient $\calM_{k,m}$ has the same semialgebraic dimension.
	\end{proposition}
	\begin{proof}
		The space of rank-$2k$ alternating forms on $\R^m$ fibers over the Grassmannian of $(m-2k)$-dimensional kernels. For each kernel its fiber is the open set of nondegenerate alternating forms on the quotient of dimension $2k$. Hence its dimension is
		\[
		2k(m-2k)+\frac{2k(2k-1)}2=d_{k,m}.
		\]
		The row restrictions in \eqref{Kspace} define an open subset. Nonemptiness also follows by taking a spanning list in $E$ and adjoining nonzero columns avoiding opposites. A finite group quotient preserves semialgebraic dimension.
	\end{proof}
	
	\subsection{Dimension of the locus admitting Lagrangian subalgebras}
	Write $\calK_{k,m}^+$ for the matrices satisfying \eqref{finite} for at least one maximum matching, and $\calK_{k,m}^-=\calK_{k,m}\setminus\calK_{k,m}^+$. Their images in the moduli space are denoted by $\calM_{k,m}^{\pm}$. We first compute the dimensions of the fixed-matching strata, and then determine which stratum has largest dimension.
	
	\begin{lemma}\label{fixedrank}
		Fix a maximum matching $\mathcal P$. Let $b=\lfloor m/2\rfloor$, $r=\lceil m/2\rceil$, and let $S\subset\R^m$ be the span of its $r$ block vectors. For $T\in\mathcal X_{k,m}$ such that $T(S)$ is isotropic, put $d=\dim T(S)$. Then
		\[
		\max(0,2k-b)\leq d\leq k.
		\]
		Whenever the corresponding stratum is nonempty, its codimension in $\mathcal X_{k,m}$ is
		\begin{equation}\label{cd}
			c(d)=(2k-d)(r-d)+\frac{d(d-1)}2.
		\end{equation}
	\end{lemma}
	\begin{proof}
		The block vectors have disjoint supports and hence are independent. A complementary subspace to $S$ has dimension $b$. Surjectivity of $T$ gives $2k\leq d+b$, while isotropy gives $d\leq k$.
		
		First choose the isotropic image $\Lambda=T(S)$. Its isotropic Grassmannian has dimension
		\begin{equation}\label{igrdim}
			\dim\IGr(d,E)=d(2k-d)-\frac{d(d-1)}2.
		\end{equation}
		To justify the equation count, write $\tau$ for the symplectic form of $E$ and let $(v_1,\ldots,v_d)$ be an independent isotropic frame. The isotropy map on frames is $(v_i)\mapsto(\tau(v_i,v_j))_{i<j}$. Choose vectors $w_j$ satisfying $\tau(v_i,w_j)=\delta_{ij}$. For any skew-symmetric matrix $A$ of size $d$, the variation $\dot v_j=\frac12\sum_i A_{ij}w_i$ gives
		\[
		\tau(\dot v_i,v_j)+\tau(v_i,\dot v_j)=A_{ij}.
		\]
		Thus the differential is surjective at every isotropic frame. The isotropy equations are independent, and quotienting the frame space by $\mathrm{GL}_d$ subtracts $d^2$ dimensions, giving \eqref{igrdim} (also valid at $d=0$).
		
		Once $\Lambda$ is fixed, surjective maps $S\to \Lambda$ have dimension $rd$, and maps from the complement of $S$ to $E$ have dimension $2kb$. The resulting parameter space has dimension
		\[
		d(2k-d)-\frac{d(d-1)}2+rd+2kb.
		\]
		Requiring the full map $T$ to be surjective and its columns to be admissible imposes open conditions. If this open stratum is nonempty, its dimension is unchanged. Subtracting from $2km$ yields \eqref{cd}.
	\end{proof}
	
	\begin{lemma}\label{toprank}
		With $b,r$ as in Lemma~\ref{fixedrank}, the function $c(d)$ is strictly decreasing on the integers $0\leq d\leq k$. For every maximum matching the stratum $d=k$ is nonempty in $\mathcal X_{k,m}$.
	\end{lemma}
	\begin{proof}
		For $0\leq d<k$, direct subtraction gives
		\[
		c(d+1)-c(d)=3d+1-2k-r\leq-2,
		\]
		since $r\geq k$. It remains to construct admissible data in the top stratum.
		
		Fix complementary Lagrangian subspaces $\Lambda,\Lambda'$ of $E$. Map the $r$ block-sum vectors to nonzero vectors in $\Lambda$ spanning $\Lambda$, and map the $b$ pair-difference vectors to nonzero vectors in $\Lambda'$ spanning $\Lambda'$ and distinct up to sign. Both choices are possible because $r,b\geq k$. The block sums and pair differences together form a basis of $\R^m$, so these assignments define a surjective map $T$.
		
		For a paired block, its original columns are half the sum plus or minus half the difference. They are nonzero, and are not opposite because the sum is nonzero. Columns from distinct pairs cannot be opposite because their difference images are distinct up to sign. A singleton, if present, lies in $\Lambda\setminus\{0\}$ and cannot be opposite to a paired column, which has nonzero $\Lambda'$-component. The list is therefore admissible, and $T(S)=\Lambda$ has dimension $k$.
	\end{proof}
	
	\begin{theorem}\label{dimension}
		For every $k\geq1$ and $m\geq2k$, the locus $\calM_{k,m}^+$ is nonempty, and its codimension in $\calM_{k,m}$ is
		\begin{equation}\label{codim}
			c_{k,m}=k\left(\left\lceil\frac m2\right\rceil-k\right)+\frac{k(k-1)}2.
		\end{equation}
		For $(k,m)=(1,2)$ it is the whole moduli space. Otherwise $\calK_{k,m}^-$ is nonempty, relatively Zariski open and Euclidean dense in $\calK_{k,m}$, and $\calM_{k,m}^-$ is open dense in $\calM_{k,m}$.
	\end{theorem}
	\begin{proof}
		For each fixed maximum matching $\mathcal P$, Lemmas~\ref{fixedrank} and \ref{toprank} give codimension $c(k)$ for its locus in $\mathcal X_{k,m}$. Every nonempty stratum with $d<k$ has strictly larger codimension.
		
		Each fixed-matching locus is $\Sp(E)$-invariant and is the full inverse image under $\Phi$ of the linear section $C_{\mathcal P}^tKC_{\mathcal P}=0$. Theorem~\ref{classification} gives local principal-bundle trivializations, so passing to $\calK_{k,m}$ subtracts the same fiber dimension $k(2k+1)$ from the ambient space and the locus. Codimension is therefore preserved. The finite union over all maximum matchings still has codimension $c(k)$, and the finite permutation quotient preserves both semialgebraic dimensions. Substituting $d=k$ in \eqref{cd} yields \eqref{codim}.
		
		For $(1,2)$ the matching condition is vacuous. Otherwise $c_{k,m}>0$ and the successful locus is a finite union of relatively closed linear sections of smaller dimension in the smooth manifold $\calK_{k,m}$. Its complement is relatively Zariski open and Euclidean open dense; the quotient map by the finite permutation action gives the corresponding statement for $\calM_{k,m}$.
	\end{proof}
	
	\begin{remark}
		For a fixed maximum matching, its entire admissible locus is the relative closure of the stratum $\dim T(S)=k$. Indeed, extend any lower-dimensional isotropic image $T(S)$ to a Lagrangian subspace $\Lambda\subset E$. Since $r\geq k$, perturb $T|_S$ to a surjection onto $\Lambda$, keeping $T$ fixed on a complement of $S$. Admissibility is open, so sufficiently small perturbations are still admissible. The same closure statement holds after passage to the matrix quotient and the finite permutation quotient (taking the union over all matchings in the latter case).
	\end{remark}
	
	\begin{remark}
		All moduli dimensions are real semialgebraic dimensions. Distinct matching loci can intersect and the finite permutation quotient need not be smooth. The parametrization in Proposition~\ref{alllag} describes actual Lagrangian subalgebras, not their orbits under symplectic automorphisms.
	\end{remark}
	
	\section{Examples in dimensions six to twelve}\label{sec:low}
	Theorems~\ref{classification} and \ref{matching} provide a uniform classification by matrix representatives, together with a finite test distinguishing the locus $\calM^+_{k,m}$ with Lagrangian subalgebras from the locus $\calM^-_{k,m}$ without them. We illustrate the classification in the first four nonzero irreducible dimensions. Dimension twelve is the first dimension with two distinct structural strata. Throughout, the rank and row restrictions in \eqref{Kspace} and the simultaneous permutation equivalence in \eqref{moduli} are imposed.
	
	\subsection{Dimension six}
	In dimension six the only possible pair is $(k,m)=(1,2)$. The matrix has the form
	\[
	K=\begin{pmatrix}0&a\\-a&0\end{pmatrix},\qquad a>0,
	\]
	after permutation. In the basis $h_1,h_2,x_1,y_1,x_2,y_2$ the brackets are $[h_i,x_i]=y_i$, $[h_i,y_i]=-x_i$, and the symplectic form is $a^{-1}h^1\wedge h^2+x^1\wedge y^1+x^2\wedge y^2$. Every such pair admits a Lagrangian subalgebra, for example the span of $h_1-h_2,x_1+x_2,y_1-y_2$.
	
	\subsection{Dimension eight}
	In dimension eight the only stratum is $(k,m)=(1,3)$; compare the low-dimensional classification in \cite[Section~2.2]{AEMS}. Its representatives are given by \eqref{runningK}, modulo the permutation equivalence, with brackets and symplectic form in Section~\ref{sec:running}. Equation \eqref{dim8} distinguishes $\calM^+_{1,3}$ from $\calM^-_{1,3}$.
	For instance, with $a=1$, the two matrices
	\[
	K_+=\begin{pmatrix}0&1&1/2\\-1&0&-1/2\\-1/2&1/2&0\end{pmatrix},\qquad
	K_-=\begin{pmatrix}0&1&1/3\\-1&0&-1/2\\-1/3&1/2&0\end{pmatrix}
	\]
	are admissible and have rank two. The corresponding brackets are those in Section~\ref{sec:running}, with $(p,q)=(1/2,1/2)$ and $(1/2,1/3)$ respectively. Both have symplectic form $h^1\wedge h^2+\sum_{j=1}^3 x^j\wedge y^j$. To check the matching equations directly, use the coordinates of the characters in $(h^1,h^2)$. The following array lists each pair sum, the remaining singleton, and their determinant:
	\[
	\begin{array}{c|ccc|ccc}
		&\multicolumn{3}{c|}{K_+}&\multicolumn{3}{c}{K_-}\\
		\mathcal P&\text{sum}&\text{singleton}&\det&\text{sum}&\text{singleton}&\det\\ \hline
		12|3&(1,1)&(1/2,1/2)&0&(1,1)&(1/2,1/3)&-1/6\\
		13|2&(3/2,1/2)&(0,1)&3/2&(3/2,1/3)&(0,1)&3/2\\
		23|1&(1/2,3/2)&(1,0)&-3/2&(1/2,4/3)&(1,0)&-4/3
	\end{array}
	\]
	For $K_+$ the subspace
	\[
	\mathfrak l=\operatorname{span}(h_1-h_2,x_1+x_2,y_1-y_2,x_3)
	\]
	is a Lagrangian subalgebra, whereas $K_-$ admits none by \eqref{dim8}.
	
	\subsection{Dimension ten}
	Here $(k,m)=(1,4)$. Write $K=(K_{ij})$. Its rank is two, equivalently its Pfaffian vanishes and $K\ne0$:
	\[
	K_{12}K_{34}-K_{13}K_{24}+K_{14}K_{23}=0.
	\]
	The row restrictions remain in force. There are exactly three maximum matchings, so the existence criterion is
	\begin{equation}\label{dim10}
		L_{12|34}(K)L_{13|24}(K)L_{14|23}(K)=0,
	\end{equation}
	where
	\begin{align*}
		L_{12|34}&=K_{13}+K_{14}+K_{23}+K_{24},\\
		L_{13|24}&=K_{12}+K_{14}-K_{23}+K_{34},\\
		L_{14|23}&=K_{12}+K_{13}-K_{24}-K_{34}.
	\end{align*}
	Together with \eqref{Kspace} and permutation equivalence these equations distinguish $\calM^+_{1,4}$ from $\calM^-_{1,4}$. No additional singleton tests are needed.
	
	For a concrete representative in the successful locus, choose $H=\R^2$, $\eta=h^1\wedge h^2$, and the character list
	\[
	(h^1,h^2,h^1+2h^2,2h^1+h^2).
	\]
	The sum of the first pair is $h^1+h^2$, and the sum of the second is $3(h^1+h^2)$. Their annihilator is the line $\R(h_1-h_2)$, so the matching constructs a Lagrangian subalgebra. For an example in the complement take
	\[
	(h^1,h^2,2h^1+3h^2,4h^1+8h^2).
	\]
	Both lists are admissible. In the coordinates $(h^1,h^2)$, the pair sums and their determinants for the two examples are
	\[
	\begin{array}{c|ccc|ccc}
		&\multicolumn{3}{c|}{\text{with Lagrangian}}&\multicolumn{3}{c}{\text{without Lagrangian}}\\
		\mathcal P&\text{first sum}&\text{second sum}&\det&\text{first sum}&\text{second sum}&\det\\ \hline
		12|34&(1,1)&(3,3)&0&(1,1)&(6,11)&5\\
		13|24&(2,2)&(2,2)&0&(3,3)&(4,9)&15\\
		14|23&(3,1)&(1,3)&8&(5,8)&(2,4)&4
	\end{array}
	\]
	In the second example all three determinants are nonzero.
	
	For both ten-dimensional examples, use the basis $(h_1,h_2,x_1,y_1,\ldots,x_4,y_4)$. The brackets and symplectic form are explicitly
	\[
	\begin{aligned}
		[h_1,x_j]&=a_jy_j,&[h_1,y_j]&=-a_jx_j,\\
		[h_2,x_j]&=b_jy_j,&[h_2,y_j]&=-b_jx_j,\\
		\omega&=h^1\wedge h^2+\sum_{j=1}^4 x^j\wedge y^j,
	\end{aligned}
	\]
	where all other brackets vanish up to skew-symmetry, and the coefficients are the columns of the following matrices:
	\[
	F_{10,+}=\begin{pmatrix}1&0&1&2\\0&1&2&1\end{pmatrix},\qquad
	F_{10,-}=\begin{pmatrix}1&0&2&4\\0&1&3&8\end{pmatrix}.
	\]
	For the first example the signed frequencies of $h_1-h_2$ are $(1,-1,-1,1)$, so an explicit Lagrangian subalgebra is
	\[
	\operatorname{span}(h_1-h_2,x_1+x_2,y_1-y_2,x_3+x_4,y_3-y_4).
	\]
	The second example has no Lagrangian subalgebra by the three nonzero determinants above.
	
	\subsection{Dimension twelve}
	There are two disjoint intrinsic possibilities, $(k,m)=(1,5)$ and $(2,4)$.
	
	For $(1,5)$ the matrix is $5\times5$ of rank two. A maximum matching has one singleton and two pairs. Choose a singleton $s$ and a partition $\{i,j\}\sqcup\{u,v\}$ of the four remaining indices. The equations for that matching are
	\begin{equation}\label{dim12five}
		\begin{aligned}
			K_{si}+K_{sj}&=0,\\
			K_{su}+K_{sv}&=0,\\
			K_{iu}+K_{iv}+K_{ju}+K_{jv}&=0.
		\end{aligned}
	\end{equation}
	There are fifteen such matchings. The first two equations say that $\chi_i+\chi_j$ and $\chi_u+\chi_v$ belong to the symplectic orthogonal of $\chi_s$ in $H^*$. Since $\chi_s\ne0$ and $\dim H^*=2$, this orthogonal is the line $\R\chi_s$. Both sums are therefore collinear with $\chi_s$, so their symplectic pairing vanishes. This proves the third equation; we retain it to exhibit the uniform matrix criterion. The Lagrangian locus has codimension two by Theorem~\ref{dimension}.
	
	For example, take $\eta=h^1\wedge h^2$ and the five characters with coordinate columns
	\[
	F_{12,+}=\begin{pmatrix}1&0&2&1&3\\0&1&-1&2&-2\end{pmatrix},\qquad
	F_{12,-}=\begin{pmatrix}1&1&1&1&1\\1&2&4&8&16\end{pmatrix}.
	\]
	Both lists are admissible. In the first, the singleton $1$ and pairs $23$, $45$ give block sums $(1,0),(2,0),(4,0)$. An explicit Lagrangian subalgebra is
	\[
	\operatorname{span}(h_2,x_1,x_2+x_3,y_2-y_3,x_4+x_5,y_4-y_5).
	\]
	For the second list, a pair sum $(2,2^a+2^b)$ cannot be collinear with any remaining singleton $(1,2^c)$, since distinct powers of two never satisfy $2^a+2^b=2^{c+1}$. Thus none of the fifteen matchings succeeds. The brackets and form for both examples are given by the same coordinate rule as in dimension ten, now with five planes.
	
	For $(2,4)$ the matrix is $4\times4$ and invertible. The row restrictions are then automatic. The three linear functions of \eqref{dim10} again give the exact criterion, now on the full-rank open set rather than on the rank-two variety. The Lagrangian locus has codimension one. For instance, the matrices
	\[
	K_+=\begin{pmatrix}0&1&0&0\\-1&0&0&0\\0&0&0&1\\0&0&-1&0\end{pmatrix},\qquad
	K_-=\begin{pmatrix}0&1&2&3\\-1&0&4&5\\-2&-4&0&6\\-3&-5&-6&0\end{pmatrix}
	\]
	are invertible, with Pfaffians $1$ and $8$. The first satisfies $L_{12|34}=0$. For the second, the three values are
	\[
	(L_{12|34},L_{13|24},L_{14|23})=(14,6,-8),
	\]
	so it has no Lagrangian subalgebra. Taking $(h^1,\ldots,h^4)$ to be the character basis of $H^*$, both underlying algebras are $\mathfrak e(2)^{\oplus4}$, with brackets $[h_i,x_i]=y_i$, $[h_i,y_i]=-x_i$. Their symplectic forms are $\eta_\pm+\sum_{i=1}^4x^i\wedge y^i$, where the matrices of $\eta_\pm$ are $-K_\pm^{-1}$, as in Proposition~\ref{reconstruction}. Explicitly,
	\begin{align*}
		\eta_+&=h^1\wedge h^2+h^3\wedge h^4,\\
		\eta_-&=\tfrac18\big(6h^1\wedge h^2-5h^1\wedge h^3+4h^1\wedge h^4\\
		&\hspace{29mm}+3h^2\wedge h^3-2h^2\wedge h^4+h^3\wedge h^4\big).
	\end{align*}
	For $K_+$, the span of $h_1-h_2,h_3-h_4,x_1+x_2,y_1-y_2,x_3+x_4,y_3-y_4$ is a Lagrangian subalgebra. For $K_-$, the nonzero matching values rule out every Lagrangian subalgebra.
	
	\subsection{Summary of the first moduli strata}
	Table~\ref{lowtable} records the dimensions of the ambient moduli, the locus with Lagrangian subalgebras, and its codimension. The last two columns anticipate the underlying Lie algebra and K\"ahler moduli computed in Sections~\ref{sec:underlying} and \ref{sec:kahler}.
	\begin{table}[!htbp]
		\centering\small
		\caption{Moduli dimensions in dimensions six to twelve}\label{lowtable}
		\begin{tabular}{@{}rrrrrrrr@{}}
			\toprule
			$\dim\g$ & $k$ & $m$ & $\dim\calM_{k,m}$ & $\dim\calM^+_{k,m}$ & $c_{k,m}$ & $\dim\mathcal A_{k,m}$ & $\dim\mathcal M^{\mathrm{Kah}}_{k,m}$\\
			\midrule
			6&1&2&1&1&0&0&3\\
			8&1&3&3&2&1&2&5\\
			10&1&4&5&4&1&4&7\\
			12&1&5&7&5&2&6&9\\
			12&2&4&6&5&1&0&12\\
			\bottomrule
		\end{tabular}
	\end{table}
	\FloatBarrier
	All entries follow from the general classification and dimension formulas, not from separate low-dimensional classifications.
	
	\section{Underlying Lie algebra moduli}\label{sec:underlying}
	The matrix classification distinguishes symplectic pairs. Forgetting the symplectic form leads to a different equivalence relation. We first record the possible derived dimensions, then describe the underlying Lie algebra moduli and the fibers of the forgetful map.
	
	\subsection{Structural types in arbitrary dimension}
	\begin{proposition}\label{structuralcount}
		For every positive integer $n$, the number of nonempty structural strata of nonzero irreducible real symplectic Lie algebras of dimension $2n$, distinguished by the dimension of the derived ideal, is
		\begin{equation}\label{countformula}
			N(2n)=\left\lfloor\frac n3\right\rfloor.
		\end{equation}
		More precisely, their moduli space is the disjoint union
		\[
		\calM(2n)=\coprod_{k=1}^{\lfloor n/3\rfloor}\calM_{k,n-k}.
		\]
		In particular, the possible dimensions of nonzero irreducible pairs are exactly the even integers greater than or equal to six.
	\end{proposition}
	\begin{proof}
		By Theorem~\ref{admissible}, $k\geq1$, $m\geq2k$, and $k+m=n$. These conditions give $1\leq k\leq\lfloor n/3\rfloor$. Conversely, for each such $k$, take a basis of a symplectic space of dimension $2k$ as the first $2k$ characters and complete the list of $m=n-k$ characters by repetitions of one basis vector. The resulting list is admissible, hence realizes the corresponding stratum. Distinct values of $k$ give different dimensions of the intrinsic derived ideal, so their strata are disjoint.
	\end{proof}
	
	Writing $D=2n$ for the total dimension, we obtain $N(D)=\lfloor D/6\rfloor$ for positive even $D$. A new structural type appears at every positive multiple of six. In a fixed type, Proposition~\ref{ambdim} gives
	\begin{equation}\label{ambientD}
		\dim\calM_{k,n-k}=k(D-4k-1).
	\end{equation}
	This is a dimension of a parameter space, not a finite number of isomorphism classes.
	
	\subsection{Forgetting the symplectic form}
	Let $\mathcal A_{k,m}$ denote the set of isomorphism classes of real Lie algebras underlying the pairs of $\calM_{k,m}$. Let $\mathfrak S_m^{\pm}$ be the group of $m\times m$ signed permutation matrices. Its action on subspaces of $\R^m$ is induced by its standard linear action. Put
	\begin{equation}\label{kernelspace}
		\mathcal B_{k,m}=\{W\in\operatorname{Gr}_{m-2k}(\R^m):
		\varepsilon_i\notin W\ \text{for every }i\}.
	\end{equation}
	Unlike the admissible matrix space, this open subset of the Grassmannian is invariant under independent sign changes.
	
	\begin{theorem}\label{underlying}
		Two irreducible symplectic pairs with character data $(H,\eta;\chi_i)$ and $(H',\eta';\chi_i')$ have isomorphic underlying Lie algebras if and only if $k=k'$, $m=m'$ and there exist a linear isomorphism $A:H\to H'$, a permutation $\pi\in S_m$ and signs $s_i\in\{-1,1\}$ such that
		\begin{equation}\label{signedequiv}
			\chi'_{\pi(i)}\circ A=s_i\chi_i\qquad(1\leq i\leq m).
		\end{equation}
		Consequently,
		\begin{equation}\label{underlyingmoduli}
			\mathcal A_{k,m}\simeq\mathcal B_{k,m}/\mathfrak S_m^{\pm},\qquad
			\dim\mathcal A_{k,m}=2k(m-2k).
		\end{equation}
	\end{theorem}
	\begin{proof}
		The ideal $V=[\g,\g]$ is characteristic. An isomorphism of the underlying Lie algebras induces an isomorphism $A$ on the abelian quotients, identified with $H$ and $H'$, and an invertible map $B:V\to V'$. The action of a quotient element on $V$ is independent of its lift, since $V$ is abelian. Thus $B\rho(h)=\rho'(Ah)B$. After complexification the simultaneous weights of the first representation are the multiset $\{\mathrm i\chi_i,-\mathrm i\chi_i\}_{i=1}^m$. The second representation has the corresponding primed weights. Equality of these multisets after pullback by $A$ gives \eqref{signedequiv}, including multiplicities.
		
		Conversely, for each matched pair of planes choose a real invertible intertwiner: in their standard bases take the identity when $s_i=1$ and the reflection $x_i\mapsto x'_{\pi(i)}$, $y_i\mapsto-y'_{\pi(i)}$ when $s_i=-1$. Their direct sum intertwines the representations, so its direct sum with $A$ is a Lie algebra isomorphism. No symplectic condition is imposed in this argument.
		
		For a spanning list let $T:\R^m\to H^*$ send $\varepsilon_i$ to $\chi_i$. Two labeled spanning lists are equivalent under a linear isomorphism of their target spaces exactly when their kernels agree: the isomorphism is induced by $Tu\mapsto T'u$. Permutations and sign changes give the action of $\mathfrak S_m^{\pm}$ on the kernels. Nonzero columns are equivalent to $\varepsilon_i\notin\ker T$.
		
		It remains to show that every orbit in \eqref{kernelspace} has an admissible representative. For $W\in\mathcal B_{k,m}$, choose the quotient map $T:\R^m\to\R^m/W$. Its columns are nonzero and span the target. Choose a linear functional on the target nonzero on all the columns, and change the signs of the columns so that their values under this functional are positive. The new list has no opposite pair, so it is admissible after choosing any symplectic form on the target of dimension $2k$. Its kernel belongs to the original signed-permutation orbit. This proves the claimed bijection.
		
		Finally, $\mathcal B_{k,m}$ is a nonempty open subset of the Grassmannian, of dimension $(m-2k)2k$. The finite group quotient preserves semialgebraic dimension.
	\end{proof}
	
	\begin{remark}
		The row condition excluding opposite characters is essential for symplectic irreducibility but is not invariant under arbitrary sign changes. This explains why \eqref{kernelspace} is defined using only the nonzero-column condition. The sign-normalization argument in the proof ensures that no underlying isomorphism class is lost.
	\end{remark}
	
	The forgetful map $\calM_{k,m}\to\mathcal A_{k,m}$ sends the class of $K$ to the signed-permutation orbit of $\ker K$. Combining \eqref{dimambient} and \eqref{underlyingmoduli} gives
	\begin{equation}\label{dimdifference}
		\dim\calM_{k,m}-\dim\mathcal A_{k,m}=k(2k-1).
	\end{equation}
	In fact every fiber has this dimension: for an admissible kernel, the alternating matrices with that kernel correspond to the open space of nondegenerate alternating forms on the $2k$-dimensional quotient. Admissibility depends only on the kernel, and at least one kernel in each signed-permutation orbit is admissible. The fiber is obtained from finitely many such spaces by finite permutation identifications. Thus \eqref{dimdifference} measures the additional symplectic parameters even over a fixed underlying isomorphism class.
	
	\begin{corollary}\label{minimalunderlying}
		For $m=2k$ the unique underlying Lie algebra is
		\[
		\g\simeq\mathfrak e(2)^{\oplus 2k},
		\]
		where $\mathfrak e(2)$ has basis $(h,x,y)$ with $[h,x]=y$ and $[h,y]=-x$. Its dimension is $6k$. The space of isomorphism classes of irreducible symplectic pairs with underlying algebra $\mathfrak e(2)^{\oplus 2k}$ has dimension $k(2k-1)$.
	\end{corollary}
	\begin{proof}
		In this case the characters form a basis of $H^*$. In the dual basis of $H$, the model \eqref{model} is the direct sum of $2k$ copies of $\mathfrak e(2)$. Equivalently, the Grassmannian in \eqref{kernelspace} is a point. Proposition~\ref{ambdim} yields the asserted symplectic moduli dimension.
	\end{proof}
	
	\begin{corollary}\label{cardinality}
		In every nonzero irreducible dimension there are continuum many symplectic isomorphism classes. Among Lie algebras carrying an irreducible symplectic structure, there is exactly one underlying isomorphism class in dimension six and there are continuum many in each even dimension at least eight.
	\end{corollary}
	\begin{proof}
		Every nonempty $\calM_{k,m}$ has positive dimension by \eqref{dimambient}; it is a finite quotient of a real semialgebraic manifold, hence has cardinality that of $\R$. For dimension six use Corollary~\ref{minimalunderlying}. For every even $D\geq8$, the type $(k,m)=(1,D/2-1)$ has $m>2$, so \eqref{underlyingmoduli} has positive dimension. The other types cannot increase the cardinality beyond that of $\R$, since the entire moduli is a finite union of finite-dimensional real parameter spaces.
	\end{proof}
	
	\section{Flat K\"ahler geometry}\label{sec:kahler}
	We now investigate the Riemannian geometry associated with an irreducible symplectic pair. Throughout this section, compatibility means positive-definite K\"ahler compatibility: $J^2=-\Id$, $J$ is integrable, $\omega(JX,JY)=\omega(X,Y)$, and $g_J(X,Y)=\omega(X,JY)$ is positive definite. In particular, the assertions below do not concern indefinite pseudo-K\"ahler metrics. We retain the intrinsic decomposition $\g=H\ltimes V$ and the notation of \eqref{model}. Classical results of Hano \cite{Hano}, Milnor \cite{Milnor}, and Barberis, Dotti and Fino \cite{BDF} provide the context for the flatness and structure of invariant K\"ahler metrics. Our purpose is to describe the full compatible family for a fixed irreducible symplectic form, its matrix invariants, and its relation to the Lagrangian subalgebras of Section~3.
	
	\subsection{Compatible complex structures and the common connection}
	Put $J_V=\bigoplus_i J_i$. This is independent of the chosen symplectic rotation bases: on each common signed character block it is the positive complex structure determined by the representation. More explicitly, if $\chi$ is the signed character of that block, then $J_V=\rho(h)/\chi(h)$ there for any $h$ with $\chi(h)\ne0$. The absence of opposite characters makes this description unambiguous on each absolute character block.
	
	\begin{theorem}\label{kahlercompat}
		The positive compatible K\"ahler complex structures on a nonzero irreducible symplectic Lie algebra $(\g,\omega)$ are precisely
		\begin{equation}\label{kahlerJ}
			J=J_H\oplus J_V,
		\end{equation}
		where $J_H$ ranges over all positive compatible complex structures on $(H,\eta)$. Every corresponding metric is flat. All these metrics have the same Levi-Civita product
		\begin{equation}\label{canonicalconnection}
			\nabla_XY=\rho(h)v',\qquad X=h+v,\quad Y=h'+v',
		\end{equation}
		where $h,h'\in H$ and $v,v'\in V$.
	\end{theorem}
	\begin{proof}
		For existence, take any $J_H$ as stated. The resulting positive metric is the orthogonal sum of $g_H=\eta(\cdot,J_H\cdot)$ and the Euclidean metric on the rotation planes. The maps $\rho(h)$ are skew-adjoint. The product in \eqref{canonicalconnection} has zero torsion, since its commutator is $[X,Y]=\rho(h)v'-\rho(h')v$. For each $X$ the operator $\nabla_X$ is skew-adjoint, so the product is metric and hence is the Levi-Civita product. Its curvature vanishes because the $\rho(h)$ commute and $[X,Y]\in V$. Moreover, $\nabla_X$ commutes with $J$, so $\nabla J=0$. Since $\nabla$ is torsion-free, the Nijenhuis tensor
		\[
		N_J(X,Y)=[JX,JY]-[X,Y]-J[JX,Y]-J[X,JY]
		\]
		vanishes: substituting $[X,Y]=\nabla_XY-\nabla_YX$ and using $\nabla J=0$ cancels all terms. Thus the structure is K\"ahler and flat.
		
		For necessity, let $J$ be any positive compatible K\"ahler complex structure, and use its metric $g_J$. We give a direct flatness argument in this setting (compare the classical work of Hano \cite{Hano}). The Lie algebra is unimodular by \eqref{model}: $\ad_h|_V$ has trace zero and $\ad_v$ maps $H$ to $V$ and vanishes on $V$.
		
		Write $L_XY=\nabla_XY$ for the Levi-Civita product of $g_J$, and use the convention $R(X,Y)=[L_X,L_Y]-L_{[X,Y]}$. Since $\nabla J=0$, each $L_X$ commutes with $J$. The K\"ahler Ricci form $\varrho(X,Y)=\operatorname{Ric}(JX,Y)$ satisfies
		\[
		\varrho(X,Y)=\tfrac12\operatorname{tr}(JR(X,Y))
		=-\tfrac12\operatorname{tr}(JL_{[X,Y]}),
		\]
		where the commutator term vanishes by cyclicity of the trace. Thus $\varrho=d\theta$, with $\theta(X)=\tfrac12\operatorname{tr}(JL_X)$. Put $n=k+m$. The K\"ahler contraction identity and $d\omega=0$ give
		\[
		\frac{\operatorname{scal}(g_J)}{2n}\,\omega^n
		=\varrho\wedge\omega^{n-1}
		=d(\theta\wedge\omega^{n-1})=0.
		\]
		The last equality holds because, on a unimodular Lie algebra, the Chevalley--Eilenberg differential vanishes on forms of degree $2n-1$: for a volume form $\nu$, $d(\iota_X\nu)=-(\operatorname{tr}\ad_X)\nu$, and such contractions span that degree. Hence $\operatorname{scal}(g_J)=0$.
		
		Let $\mathfrak b=V^{\perp_{g_J}}$, choose orthonormal bases $(b_i)$ of $\mathfrak b$ and $(u_a)$ of $V$, and write $D_i=\ad_{b_i}|_V$. As $V$ is the abelian derived ideal, $[b_i,b_j]\in V$ and the matrices of $\ad_{b_i}$ in $\mathfrak b\oplus V$ are block lower triangular with diagonal blocks $0,D_i$. The operators $\ad_{u_a}$ have square zero. The unimodular scalar curvature formula, with $(e_\mu)$ the combined orthonormal basis, is
		\[
		\operatorname{scal}(g_J)=-\tfrac14\sum_{\mu,\nu}\|[e_\mu,e_\nu]\|^2
		-\tfrac12\sum_\mu\operatorname{tr}(\ad_{e_\mu}^2).
		\]
		This is the trace of the usual unimodular Ricci formula (or follows by contracting the Koszul formula). In the present decomposition it becomes
		\begin{align*}
			\operatorname{scal}(g_J)
			&=-\tfrac14\sum_{i,j}\|[b_i,b_j]\|^2
			-\tfrac12\sum_i(\|D_i\|_{\mathrm{HS}}^2+\operatorname{tr}(D_i^2))\\
			&=-\tfrac14\sum_{i,j}\|[b_i,b_j]\|^2
			-\sum_i\left\|\tfrac12(D_i+D_i^*)\right\|_{\mathrm{HS}}^2.
		\end{align*}
		Here $D_i^*$ is the metric adjoint and $\|\cdot\|_{\mathrm{HS}}$ is the Hilbert--Schmidt norm; the last identity follows by expanding the norm of the symmetric part. Positivity and zero scalar curvature imply $[b_i,b_j]=0$ and $D_i^*=-D_i$ for all indices. In particular $\mathfrak b$ is abelian and its action on $V$ is skew-adjoint. The torsion-free metric product is therefore $\nabla_{b+v}(b'+v')=[b,v']$. Its curvature vanishes since the actions of the abelian $\mathfrak b$ commute and $[\g,\g]=V$. This proves flatness without invoking a general flatness theorem; the resulting decomposition is also the one described by Milnor \cite[Theorem~1.5]{Milnor}.
		
		The common kernel of the operators $\nabla_{b+v}=\ad_b$ is precisely $\mathfrak b$: a vector in $V$ annihilated by every $\ad_b$ is central, and the center is zero by irreducibility, since every central line is isotropic. Since $\nabla J=0$, this common kernel is $J$-invariant, and its metric orthogonal $V$ is also $J$-invariant. As $\omega(X,Y)=g_J(JX,Y)$, it follows that $\mathfrak b=V^{\perp_\omega}=H$.
		
		The restriction $J|_V$ commutes with every $\rho(h)$. Choose a generic $h_0$ separating the absolute character blocks as in the proof of Theorem~\ref{admissible}. The spectral projectors of $\rho(h_0)^2$ show that $J$ preserves these blocks. On a block of repeated signed character $\chi$, the action of $h_0$ is a nonzero multiple of the positive complex structure $\mathcal I_\chi=J_V|_{V_\chi}$. Thus $J$ commutes with $\mathcal I_\chi$. The operator $-\mathcal I_\chi J$ is an involution. If it had a nonzero vector $v$ of eigenvalue $-1$, then $Jv=-\mathcal I_\chi v$, so $\omega(v,Jv)=-\omega(v,\mathcal I_\chi v)<0$. This contradicts positivity. An involution with no negative eigenspace is the identity, whence $J=\mathcal I_\chi$ on the block. This proves \eqref{kahlerJ} and, by the existence computation, \eqref{canonicalconnection} for every compatible K\"ahler metric.
	\end{proof}
	
	\begin{corollary}\label{affinecanonical}
		The product \eqref{canonicalconnection} is an intrinsic torsion-free flat symplectic connection of the pair $(\g,\omega)$. It is the common Levi-Civita connection of all positive compatible K\"ahler metrics. It is preserved by every symplectic Lie algebra automorphism.
	\end{corollary}
	\begin{proof}
		The torsion and curvature calculations were given above. Each $\nabla_X$ vanishes on $H$ and acts on $V$ by an infinitesimal symplectic endomorphism, so $\nabla\omega=0$. The splitting and bracket determining \eqref{canonicalconnection} are intrinsic, which gives the automorphism assertion.
	\end{proof}
	
	\subsection{Matrix classification and K\"ahler moduli}
	The action of $\operatorname{Aut}(\g,\omega)$ on $H$ factors through a finite group, since by Theorem~\ref{equiv} it permutes the spanning signed characters. Denote its image in $\Sp(H,\eta)$ by $\mathcal F_{\g,\omega}$. Let $\mathcal J_\omega(\g)$ denote the space of compatible K\"ahler complex structures before quotienting by automorphisms. Theorem~\ref{kahlercompat} identifies it with the space of positive compatible complex structures on $(H,\eta)$. The symplectic group acts transitively on these structures by conjugation; the stabilizer of any one is a unitary group. Consequently
	\begin{equation}\label{kahlerfiber}
		\mathcal J_\omega(\g)\simeq\Sp(2k,\R)/\mathrm U(k),\qquad
		\dim\mathcal J_\omega(\g)=k(k+1).
	\end{equation}
	Automorphisms acting trivially on $H$ commute with $J_V$ and hence fix every structure in \eqref{kahlerJ}. Thus the space of isomorphism classes over a fixed symplectic pair is $\mathcal J_\omega(\g)/\mathcal F_{\g,\omega}$, not necessarily the symmetric space itself.
	
	For a compatible structure $J$, define the symmetric Gram matrix $\Gamma$ by
	\[
	\Gamma_{ij}=g_H^\vee(\chi_i,\chi_j),
	\]
	where $g_H^\vee$ is the dual scalar product of $g_H$. Together with $K_{ij}=\eta^\vee(\chi_i,\chi_j)$, it provides a complete matrix invariant. In the next theorem $\bar\Gamma,\bar K$ denote the induced bilinear forms on the common quotient $\R^m/\ker K$. We use matrices in any basis of this quotient when writing $\bar\Gamma^{-1}\bar K$.
	
	\begin{theorem}\label{kahlerclassification}
		Let $\mathcal M^{\mathrm{Kah}}_{k,m}$ be the space of isomorphism classes of K\"ahler Lie algebras whose symplectic pairs are nonzero and irreducible, with $\dim H=2k$ and $\dim V=2m$. Isomorphisms are Lie algebra isomorphisms preserving both $\omega$ and $J$ (equivalently all the K\"ahler data). Over a fixed symplectic pair the equivalence is the finite quotient by $\mathcal F_{\g,\omega}$ just described. This space is the quotient by simultaneous index permutations of the pairs $(K,\Gamma)$ satisfying
		\begin{equation}\label{kahlergram}
			\begin{gathered}
				K\in\calK_{k,m},\qquad \Gamma=\Gamma^t\geq0,\qquad \ker \Gamma=\ker K,\\
				(\bar\Gamma^{-1}\bar K)^2=-\Id.
			\end{gathered}
		\end{equation}
		The last identity is equivalent to compatibility of the positive form $\bar\Gamma$ with the symplectic form $\bar K$. Moreover,
		\begin{equation}\label{kahlerdim}
			\dim\mathcal M^{\mathrm{Kah}}_{k,m}=k(2m-k).
		\end{equation}
	\end{theorem}
	\begin{proof}
		For a given K\"ahler structure the character map $T$ is onto. Its two pullback forms therefore have the common kernel $\ker T$, and the quotient carries the dual compatible symplectic and metric forms. In coordinates on $H$, if $\eta$ has matrix $M$ and $g_H$ has matrix $N$, the dual forms have matrices $-M^{-1}$ and $N^{-1}$. Since $J_H=M^{-1}N$ squares to $-\Id$, the dual forms satisfy the last identity in \eqref{kahlergram}.
		
		Conversely, on the quotient the form $\bar\Gamma$ is positive definite. The endomorphism $\mathcal I=\bar K^{-1}\bar\Gamma$ satisfies $\mathcal I^2=-\Id$ by the last condition; it preserves $\bar K$ and $\bar K(\cdot,\mathcal I\cdot)=\bar\Gamma$. The reconstruction of Theorem~\ref{classification} produces the irreducible symplectic pair, and the compatible dual forms give a positive compatible structure on $H$. Extend it using Theorem~\ref{kahlercompat}. This recovers the two Gram matrices. More explicitly, using the index set $I_0$ of Proposition~\ref{reconstruction}, the matrices of $\eta,g_H,J_H$ in its basis of $H$ are respectively
		\begin{equation}\label{kahlerreconstruct}
			-K_{I_0}^{-1},\qquad \Gamma_{I_0}^{-1},\qquad -K_{I_0}\Gamma_{I_0}^{-1}.
		\end{equation}
		Here $\Gamma_{I_0}$ is positive definite because the corresponding characters are independent. On $V$ the complex structure and metric are the standard ones of \eqref{model}.
		
		If two labeled configurations have the same pair of Gram matrices, the map sending their corresponding characters to one another is well defined because the kernels agree. It preserves both dual forms and hence intertwines their compatible complex structures. Its dual inverse on $H$, together with the corresponding identification of the rotation planes, is a K\"ahler isomorphism. The same argument after a permutation proves sufficiency for unordered lists. Conversely, a K\"ahler isomorphism gives the signed matching of Theorem~\ref{equiv} and preserves both Gram matrices. This proves the classification.
		
		Before taking the permutation quotient, the space of admissible pairs $(K,\Gamma)$ is a smooth bundle over $\calK_{k,m}$ with fiber $\Sp(2k,\R)/\mathrm U(k)$: the local symplectic frames constructed in the proof of Theorem~\ref{classification} trivialize the bundle of compatible positive forms. Equivalently, \eqref{kahlergram} describes a semialgebraic parameter space, and the finite permutation quotient preserves its dimension. Proposition~\ref{ambdim} and \eqref{kahlerfiber} give
		\[
		k(2m-2k-1)+k(k+1)=k(2m-k).
		\]
	\end{proof}
	
	The Lagrangian condition depends on $K$ alone. In particular the inverse image of $\calM_{k,m}^+$ in the K\"ahler moduli has codimension $c_{k,m}$ as in \eqref{codim}; this follows either by the local bundle description before the finite quotient or by adding the constant fiber dimension to each fixed-matching locus. Moreover, before taking the permutation quotient, the inverse image of $\calK^-_{k,m}$ under the bundle projection $(K,\Gamma)\mapsto K$ is the restriction of a locally trivial bundle to a relatively open dense subset of the base. It is open dense in the total space, as is seen in each product trivialization. Its image under the finite permutation quotient is again open dense. Thus absence of Lagrangian subalgebras remains generic for the K\"ahler structures in every irreducible stratum of dimension at least eight.
	
	For example, in dimension six, $K=\left(\begin{smallmatrix}0&a\\-a&0\end{smallmatrix}\right)$ with $a>0$. Condition \eqref{kahlergram} says precisely that $\Gamma$ is a positive definite symmetric $2\times2$ matrix with $\det \Gamma=a^2$. There is no nontrivial permutation fixing this normalized $K$. Hence the K\"ahler classes in this stratum have three parameters: $a$ and the two parameters of such a $\Gamma$. The same formula \eqref{kahlerreconstruct} applies to the examples in dimensions eight, ten and twelve.
	
	\subsection{Totally geodesic Lagrangian subalgebras}
	The connection in Theorem~\ref{kahlercompat} makes the algebraic description of Section~3 directly applicable to Riemannian geometry. We emphasize that this connection is the Levi-Civita connection, not an arbitrary left-invariant affine connection associated with a symplectic form.
	
	\begin{theorem}\label{laggeodesic}
		Every Lagrangian subalgebra $\mathfrak l$ of an irreducible symplectic Lie algebra is totally geodesic for every positive compatible K\"ahler metric. More precisely,
		\begin{equation}\label{lagparallel}
			\nabla_{\mathfrak l}\mathfrak l\subseteq \mathfrak l\cap[\g,\g].
		\end{equation}
		The corresponding connected immersed subgroup is flat and minimal for the induced metric.
	\end{theorem}
	\begin{proof}
		Use the triple $(W,B_0,f)$ of Proposition~\ref{alllag}. Its conditions imply that the induced action of $W$ on $B_0^{\perp_\sigma}/B_0$ is trivial, or equivalently
		\[
		\rho(W)B_0^{\perp_\sigma}\subseteq B_0.
		\]
		For $X=h+v$ and $Y=h'+v'$ in $\mathfrak l$ one has $h,h'\in W$ and $v,v'\in B_0^{\perp_\sigma}$. Therefore $\nabla_XY=\rho(h)v'\in B_0=\mathfrak l\cap V$ by \eqref{canonicalconnection}. The second fundamental form vanishes, proving total geodesicity and minimality. Flatness follows by restriction of the ambient flat connection.
	\end{proof}
	
	\begin{corollary}\label{globalmodel}
		The simply connected Lie group of an irreducible pair, with any positive compatible K\"ahler metric, is globally isomorphic as a K\"ahler manifold to a complex Euclidean space. In its semidirect-product coordinates the connected Lie subgroup associated with any Lagrangian subalgebra $\mathfrak l$ is the linear subspace $\mathfrak l\subset H\oplus V$; it is closed, embedded, complete and totally geodesic.
	\end{corollary}
	\begin{proof}
		The simply connected group $\mathsf G$ is $H\times V$ with multiplication
		\[
		(h,v)(h',v')=(h+h',v+\exp(\rho(h))v').
		\]
		The differential of left translation at the identity is $(a,b)\mapsto(a,\exp(\rho(h))b)$. The exponential acts by unitary maps on $V$, so in these global coordinates the metric and complex structure are constant, namely $g_H\oplus g_V$ and $J_H\oplus J_V$. This proves the Euclidean assertion; it is a statement about K\"ahler manifolds, not about Lie group isomorphisms to an abelian group.
		
		For a Lagrangian subalgebra use the notation of Theorem~\ref{laggeodesic}. Since $\rho(h)$ preserves $B_0$ and has trivial induced action on $B_0^{\perp_\sigma}/B_0$ for $h\in W$, one has $(\exp(\rho(h))-\Id)v'\in B_0$ for $v'\in B_0^{\perp_\sigma}$. The product of two points of the linear subspace $\mathfrak l$ thus belongs to it: it differs from their vector sum by an element of $B_0$. The inverse of $(h,v)$ is $(-h,-\exp(-\rho(h))v)$, which belongs to $\mathfrak l$ by the same argument. Hence this linear subspace is a connected Lie subgroup with the prescribed Lie algebra. Its geometric properties follow immediately from the constant Euclidean metric.
	\end{proof}
	
	Consequently \eqref{finite} is also an exact criterion for the existence of connected Lagrangian Lie subgroups that are totally geodesic for all compatible K\"ahler metrics. The restriction to Lie subgroups is essential: the Euclidean manifold has many Lagrangian affine planes irrespective of whether such a plane is a subgroup of its specified nonabelian Lie group.
	
	\section{Application to symplectic reduction}
	Let $(\g,\omega)$ be an arbitrary real symplectic Lie algebra, and let $\mathfrak i$ be an isotropic ideal. Its orthogonal $\mathfrak i^{\perp_\omega}$ is a subalgebra by closedness, and the quotient $\mathfrak i^{\perp_\omega}/\mathfrak i$ carries the induced symplectic form. For completeness, we record the elementary argument relating Lagrangian subalgebras under reduction, as in \cite[Propositions~2.18 and 3.12]{BCpreprint}.
	\begin{proposition}\label{reduction}
		The pair $(\g,\omega)$ admits a Lagrangian subalgebra if and only if its reduction by $\mathfrak i$ admits one.
	\end{proposition}
	\begin{proof}
		Let $\pi:\mathfrak i^{\perp_\omega}\to \mathfrak i^{\perp_\omega}/\mathfrak i$ be the quotient map. The inverse image of a Lagrangian subalgebra in the quotient is a Lie subalgebra and isotropic. Its dimension is $\dim \mathfrak i+\tfrac12(\dim\g-2\dim \mathfrak i)=\tfrac12\dim\g$, so it is Lagrangian.
		
		Conversely, given a Lagrangian subalgebra $\mathfrak l\subset\g$, take the image of $\mathfrak l\cap \mathfrak i^{\perp_\omega}$ under $\pi$. This is isotropic and a Lie subalgebra. Write $\dim\g=2n$, $\dim \mathfrak i=s$, and $\dim(\mathfrak l\cap \mathfrak i)=a$. The pairing between $\mathfrak i$ and $\mathfrak l$ has rank $s-a$, because $\mathfrak l^{\perp_\omega}=\mathfrak l$. Therefore $\dim(\mathfrak l\cap \mathfrak i^{\perp_\omega})=n-s+a$, and its quotient image has dimension $n-s$, as required.
	\end{proof}
	
	\begin{theorem}\label{general}
		Let $(\g,\omega)$ be a real symplectic Lie algebra and let $(\mathfrak b,\bar\omega)$ be the irreducible base of a complete reduction sequence. If $\mathfrak b=0$, then $\g$ admits a Lagrangian subalgebra. Otherwise choose the admissible matrix $K$ associated to $(\mathfrak b,\bar\omega)$ by Theorem~\ref{classification}. Then $\g$ admits a Lagrangian subalgebra if and only if $C_{\mathcal P}^tKC_{\mathcal P}=0$ for at least one maximum matching $\mathcal P$.
	\end{theorem}
	\begin{proof}
		Apply Proposition~\ref{reduction} successively along a complete reduction sequence. The zero algebra admits its zero Lagrangian subalgebra, and for a nonzero irreducible base Theorem~\ref{matching} is applicable. Independence of the reduction sequence follows from the uniqueness of the irreducible base \cite{BC,BCpreprint} and the permutation invariance of the matrix criterion.
	\end{proof}
	
	\section{Conclusion}
	Irreducible real symplectic Lie algebras admit a uniform parameterization by fixed-rank alternating matrices satisfying explicit row conditions, modulo a finite permutation action. In this model the existence of a Lagrangian subalgebra is expressed by finitely many linear equations associated with maximum matchings of the character indices. The successful locus has the codimension in \eqref{codim}, while its complement is generic in all nonzero irreducible dimensions greater than six. The structural count \eqref{countformula} identifies the possible derived dimensions, while the signed kernel quotient \eqref{underlyingmoduli} separates classification of the underlying Lie algebras from classification of symplectic pairs. The compatible positive K\"ahler structures are parametrized by compatible complex structures on the intrinsic abelian complement and have the common connection \eqref{canonicalconnection}. Their matrix classification has dimension \eqref{kahlerdim}. Every Lagrangian subalgebra is totally geodesic for this connection, so the algebraic matching condition also characterizes the existence of totally geodesic Lagrangian Lie subgroups. The reduction theorem extends the existence test to an arbitrary symplectic Lie algebra once its irreducible base is determined.
	
	Natural further questions concern the intersections of distinct matching loci, their singularities after passing to permutation quotients, and the classification of Lagrangian subalgebras up to symplectic automorphisms of a fixed irreducible pair. Proposition~\ref{alllag} provides explicit data for the latter problem.


\begin{thebibliography}{99}
		\bibitem{ABD} A. Abouqateb, S. Benayadi and O. Dani, \emph{A complete description of solvable symplectic Lie algebras}, arXiv:2606.03449, 2026. \url{https://arxiv.org/abs/2606.03449}.
		\bibitem{AEMS} T. A\"it Aissa, S. El Bourkadi, M. W. Mansouri and S. M. Sbai, \emph{Eight-dimensional non completely reducible symplectic Lie algebras}, arXiv:2506.13699v2, 2025. \url{https://arxiv.org/abs/2506.13699v2}.
		\bibitem{BDF} M. L. Barberis, I. Dotti and A. Fino, \emph{Hyper-K\"ahler quotients of solvable Lie groups}, Journal of Geometry and Physics \textbf{56} (2006), 691--711. \url{https://doi.org/10.1016/j.geomphys.2005.04.013}.
		\bibitem{BC} O. Baues and V. Cort\`es, \emph{Symplectic Lie groups}, Ast\'erisque \textbf{379}, Soci\'et\'e Math\'ematique de France, 2016. \url{https://doi.org/10.24033/ast.981}.
		\bibitem{BCpreprint} O. Baues and V. Cort\`es, \emph{Symplectic Lie groups I--III}, arXiv:1307.1629v2, 2013. \url{https://arxiv.org/abs/1307.1629v2}.
		\bibitem{CS} R. Campoamor-Stursberg, \emph{Symplectic forms on six dimensional real solvable Lie algebras I}, arXiv:math/0507499, 2005. \url{https://arxiv.org/abs/math/0507499}.
		\bibitem{DM} J.-M. Dardi\'e and A. Medina, \emph{Double extension symplectique d'un groupe de Lie symplectique}, Advances in Mathematics \textbf{117} (1996), 208--227. \url{https://doi.org/10.1006/aima.1996.0009}.
		\bibitem{DMK} J.-M. Dardi\'e and A. Medina, \emph{Alg\`ebres de Lie k\"ahl\'eriennes et double extension}, Journal of Algebra \textbf{185} (1996), 774--795. \url{https://doi.org/10.1006/jabr.1996.0350}.
		\bibitem{Hano} J.-I. Hano, \emph{On Kaehlerian homogeneous spaces of unimodular Lie groups}, American Journal of Mathematics \textbf{79} (1957), 885--900. \url{https://doi.org/10.2307/2372440}.
		\bibitem{MR} A. Medina and P. Revoy, \emph{Groupes de Lie \`a structure symplectique invariante}, in Symplectic Geometry, Groupoids, and Integrable Systems, MSRI Publications \textbf{20}, Springer, 1991, 247--266.
		\bibitem{Milnor} J. Milnor, \emph{Curvatures of left invariant metrics on Lie groups}, Advances in Mathematics \textbf{21} (1976), 293--329. \url{https://doi.org/10.1016/S0001-8708(76)80002-3}.
		\bibitem{Ov} G. Ovando, \emph{Four dimensional symplectic Lie algebras}, Beitr\"age zur Algebra und Geometrie \textbf{47} (2006), 419--434.
	\end{thebibliography}
\end{document}